\documentclass[reqno,a4paper,11pt]{article}

\usepackage{CJK,amsmath,amsthm,dsfont,amsfonts,amssymb,fancyhdr}
\usepackage{bbm,color,soul,supertabular,longtable,verbatim,extarrows}
\usepackage{titlesec}
\usepackage{graphicx}
\usepackage{cite}
\usepackage[export]{adjustbox}
\usepackage{multirow,bm,rotating}
\usepackage[title]{appendix}
\usepackage{booktabs,makecell}
\usepackage{tikz}
\usepackage[noblocks]{authblk}
\usepackage{ulem}
\usepackage{cancel}
\usepackage{subfigure}
\usepackage[top=2.4cm,bottom=2.2cm,left=2.6cm,right=2cm]{geometry}
\usepackage{hyperref}
\usepackage{enumitem}
\usepackage{mathtools}
\usepackage{microtype}
\usepackage{thm-restate}
\usepackage{float}
\usetikzlibrary{arrows.meta,calc,positioning,decorations.pathreplacing}

\theoremstyle{definition}

\theoremstyle{plain}
\newtheorem{theorem}{Theorem}[section]
\newtheorem{lemma}{Lemma}[section]
\newtheorem{corollary}{Corollary}[section]

\newtheoremstyle{noparens}
  {}{}
  {\itshape}{}
  {\bfseries}{.}
  { }
  {\thmname{#1}\thmnumber{ #2}\mdseries\thmnote{ #3}}

\theoremstyle{noparens}

\newcommand{\gP}{\gamma_{P}}
\newcommand{\fvs}{\varphi}
\newcommand{\Tr}{\operatorname{Tr}}
\newcommand{\calM}{\mathcal{M}}

\newcommand{\floor}[1]{\left\lfloor #1\right\rfloor}
\newcommand{\ceil}[1]{\left\lceil #1\right\rceil}

\title{\textbf{Extremal power domination in claw-free diamond-free cubic graphs}}

\author{
    Zhichao Zhang\textsuperscript{1}, \quad Ruichao Niu\textsuperscript{1}\thanks{\hangindent=1.5em Corresponding author. \newline {\em E-mail addresses:} zhichao.zhang2024@outlook.com (Z. Zhang); niuruichao@muc.edu.cn (R. Niu).}
}

\date{}

\begin{document}
\maketitle
\vspace{-2em}

\begin{center}
    \emph{\textsuperscript{1}School of Science, Minzu University of China,} \\
    \emph{\textsuperscript{1}No. 27 Zhongguancun South Avenue, Beijing, 100081, China}
\end{center}

\renewcommand\abstractname{Abstract}
\begin{abstract}
Anderson and Kuenzel (Discrete Math. 345 (2022) 113113) proved that
 the power domination number of every connected claw-free diamond-free
 cubic graph $G$ of order $n$ is at most $n/6$, and asked whether equality
 holds exactly for graphs with a $C_6$-factor. We answer this question by
 giving a complete characterization of the equality cases. We show that
 the power domination number of $G$ equals $|V(G)|/6$ if and only if $G$
 is the triangle truncation $T(K_4)$ of $K_4$, or $G$ has a $C_6$-factor.
 Thus $T(K_4)$, which has order $12$, is the unique exceptional graph
 without a $C_6$-factor. In particular, for $|V(G)|\geq 18$, equality
 holds if and only if $G$ has a $C_6$-factor.
\end{abstract}

\section{Introduction}\label{sec:introduction}

Power domination was introduced by Haynes, Hedetniemi, Hedetniemi and Henning as a graph-theoretic model for placing phase measurement units (PMUs) in electric power networks \cite{HaynesEtAl2002}. The objective is to monitor an entire network while using as few PMUs as possible.

We follow Bondy and Murty~\cite{BondyMurty2008} for notation and terminology not defined in this paper.

Let $G=(V(G),E(G))$ be a finite simple graph and let $S\subseteq V(G)$. For a vertex $v\in V(G)$, let $N_G(v)$ be its open neighborhood and let $N_G[v]=N_G(v)\cup\{v\}$. For a set $S\subseteq V(G)$, write $N_G[S]=\bigcup_{v\in S}N_G[v]$. Starting from the initially selected vertex set $S$, vertices are monitored according to the following rules.

\begin{itemize}[leftmargin=2em]
  \item \textbf{Initialization Step (Domination Step):} Every vertex in $N_G[S]$ is monitored. We write $\calM_G^0(S)=N_G[S]$ for the set monitored at this step.
  \item \textbf{Propagation Step (Zero Forcing Step):} If a monitored vertex $v$ has exactly one unmonitored neighbor $u$, then $u$ becomes monitored; in this case, we say that $v$ \emph{forces} $u$. This step is repeated for as long as a force is possible.
\end{itemize}

The set of all vertices eventually monitored from $S$ is denoted by $\calM_G(S)$. If $\calM_G(S)=V(G)$, then $S$ is a \emph{power dominating set} of $G$. The minimum cardinality of a power dominating set is the \emph{power domination number}, denoted by $\gP(G)$; equivalently, $\gP(G)=\min\{|S|:S\subseteq V(G)\text{ and }\calM_G(S)=V(G)\}$. The order of $G$ is $|V(G)|$, the degree of a vertex $v$ is denoted by $d_G(v)$, and the minimum and maximum degrees of $G$ are denoted by $\delta(G)$ and $\Delta(G)$, respectively. A graph is \emph{cubic} if every vertex has degree three, and it is \emph{subcubic} if its maximum degree is at most three. For $X\subseteq V(G)$, the notation $G[X]$ denotes the subgraph induced by $X$. A \emph{claw} is an induced copy of $K_{1,3}$, while a \emph{diamond} is an induced copy of $K_4-e$, where $e$ is any edge of $K_4$. A graph is \emph{claw-free} or \emph{diamond-free} if it contains no induced claw or no induced diamond, respectively. In a loopless multigraph $H$, a \emph{$C_2$-factor} is a spanning submultigraph each of whose components consists of two vertices joined by two parallel edges. In a graph $G$, a \emph{$C_6$-factor} is a spanning subgraph each of whose components is a $6$-cycle.

The first structural and algorithmic results on power domination included hardness results on restricted graph classes and a linear-time treatment of trees \cite{HaynesEtAl2002}. Subsequent work developed the subject in several directions. Zhao, Kang and Chang obtained general order bounds and proved a sharp upper bound for connected claw-free cubic graphs \cite{ZhaoEtAl2006}; Guo, Niedermeier and Raible studied algorithms and complexity \cite{GuoEtAl2008}; and the relation between power domination and forcing processes was clarified through generalized power domination and $k$-forcing \cite{ChangEtAl2012,DorbecEtAl2013,FerreroEtAl2018}. Results for regular claw-free graphs were later extended beyond the cubic case, including a sharp theorem for connected $4$-regular claw-free graphs \cite{LuMaoWang2020}. These developments show that regularity and forbidden induced subgraphs can substantially improve general power-domination bounds, while equality cases may depend on delicate local structure.

For cubic graphs, Zhao et al. proved that every connected claw-free cubic graph $G$ of order $n$ satisfies $\gP(G)\le n/4$ and characterized the extremal graphs \cite{ZhaoEtAl2006}. Anderson and Kuenzel then imposed the additional diamond-free condition and improved the bound to
\begin{equation}\label{eq:AK-bound}
   \gP(G)\le \frac{n}{6}.
\end{equation}
They proved that the bound is sharp and that the existence of a $C_6$-factor is sufficient for equality \cite{AndersonKuenzel2022}. They consequently asked whether every connected claw-free diamond-free cubic graph attaining equality in \eqref{eq:AK-bound} must have a $C_6$-factor.

\begin{figure}[H]
    \centering
    \includegraphics[width=0.5\linewidth]{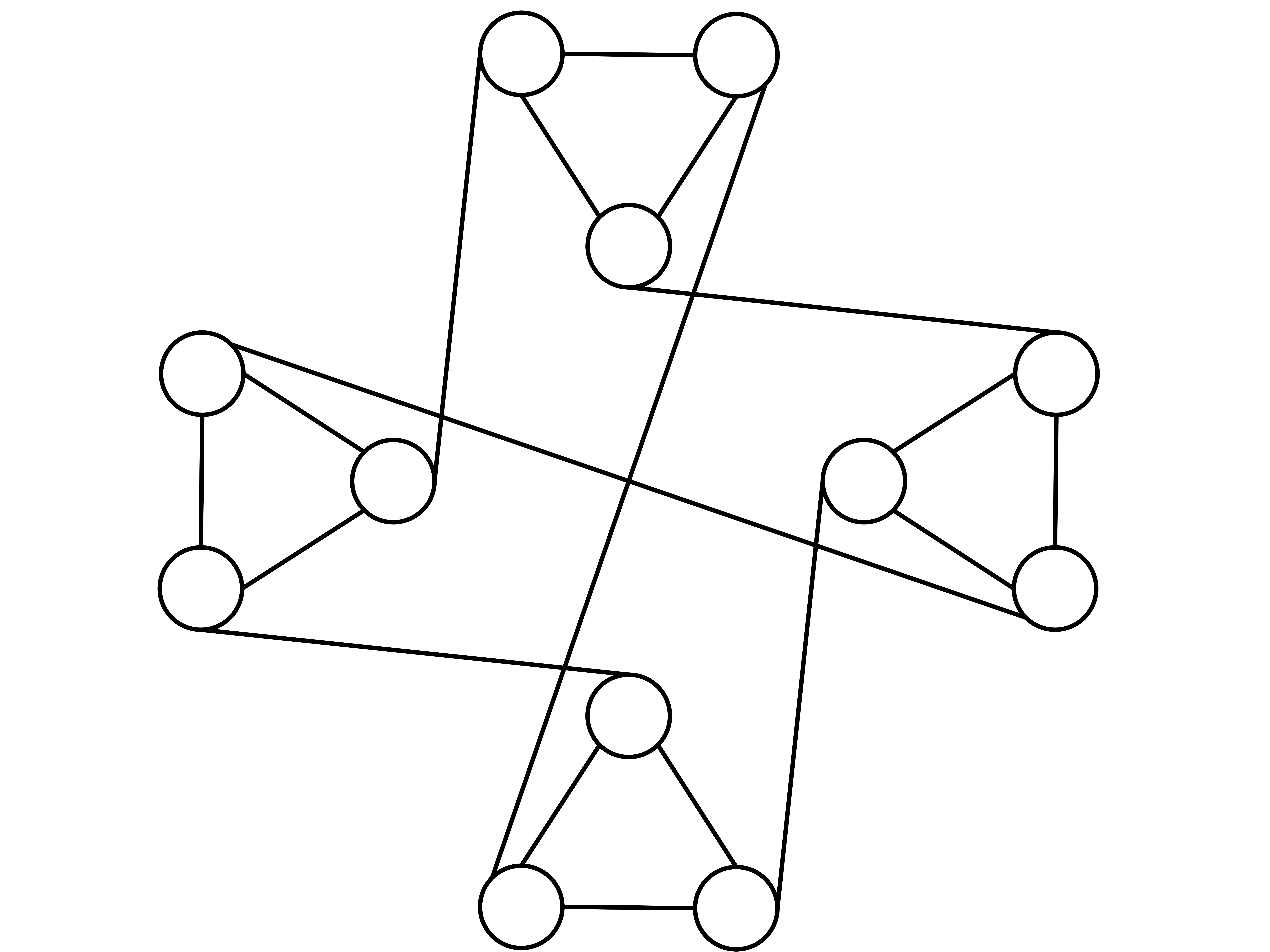}
    \caption{The unique counterexample $T(K_4)$ to the proposed $C_6$-factor characterization.}
    \label{fig:tk4}
\end{figure}

We answer this question in the negative and give a complete classification of the equality cases. There is exactly one exceptional graph without a $C_6$-factor: the $12$-vertex $T(K_4)$, shown in Figure~\ref{fig:tk4}.

Our main result is the following.

\begin{theorem}\label{thm:main}
Let $G$ be a connected simple claw-free diamond-free cubic graph and let $n=|V(G)|$. Then
\[
   \gP(G)=\frac{n}{6}
   \quad\Longleftrightarrow\quad
   G\cong T(K_4)\ \text{or}\ G\text{ has a }C_6\text{-factor}.
\]
In particular, if $n\ge 18$, then
\[
   \gP(G)=\frac{n}{6}
   \quad\Longleftrightarrow\quad
   G\text{ has a }C_6\text{-factor}.
\]
\end{theorem}

\section{Preliminaries}\label{sec:prelim}

All graphs considered in the remainder of the paper are finite and undirected. Unless explicitly called a multigraph, a graph is simple. Degrees in a loopless multigraph count edge multiplicity.

The propagation step defined in Section~\ref{sec:introduction} may be performed sequentially: simultaneous valid forces can be ordered arbitrarily without changing whether all vertices are eventually monitored. We use this sequential interpretation in the proofs below.

For a loopless multigraph $H$, a set $X\subseteq V(H)$ is a \emph{feedback vertex set} if $H-X$ is a forest. The \emph{feedback vertex number} of $H$ is
\[
\fvs(H):=
\min\bigl\{
  |X|:
  X\subseteq V(H)
  \text{ and }
  H-X\text{ is a forest}
\bigr\}.
\]
Let
\[
a(H):=
\max\bigl\{
  |A|:
  A\subseteq V(H)
  \text{ and }
  H[A]\text{ is a forest}
\bigr\}.
\]
Then
\begin{equation}\label{eq:fvs-induced-forest}
   \fvs(H)=|V(H)|-a(H).
\end{equation}

For $U\subseteq V(H)$, let $\nabla_H(U)$ denote the set of edges of $H$ with exactly one endpoint in $U$. For $x\in V(H)\setminus U$, let $e_H(x,U)$ denote the number of edges joining $x$ to vertices of $U$, counted with multiplicity.

\begin{figure}[H]
  \centering
  \includegraphics[width=0.7\textwidth]{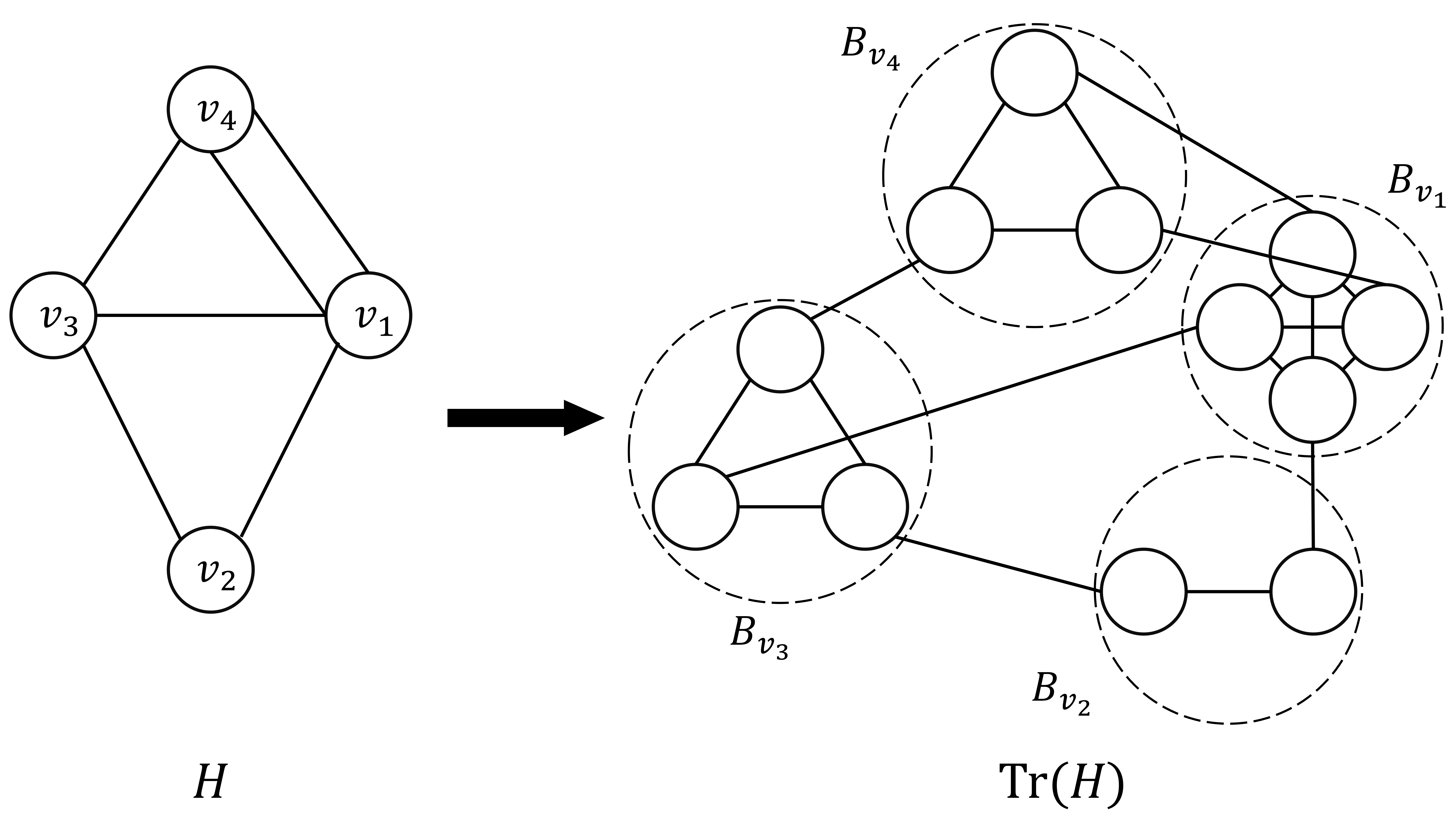}
  \caption{A loopless multigraph $H$ and its clique truncation
  $\operatorname{Tr}(H)$.}
  \label{fig:clique-truncation}
\end{figure}

Let $H$ be a loopless multigraph with $\delta(H)\ge 2$. For every vertex $v\in V(H)$, replace $v$ by a clique $B_v\cong K_{d_H(v)}$, called the \emph{block} corresponding to $v$. The vertices of $B_v$ are in one-to-one correspondence with the edge incidences at $v$ and are called the \emph{ports} of $B_v$. For each edge $e=uv\in E(H)$, join the port of $B_u$ corresponding to $e$ to the port of $B_v$ corresponding to $e$. Edges contained in a block are called \emph{internal edges}, whereas edges joining distinct blocks are called \emph{external edges}. A force whose two endpoints lie in the same block is called an \emph{internal force}. The resulting simple graph is the \emph{clique truncation} of $H$, denoted by $\Tr(H)$. The loopless multigraph $H$ and its clique truncation $\Tr(H)$ are illustrated in Figure~\ref{fig:clique-truncation}.

As observed by Alspach and Dobson~\cite{AlspachDobson2015}, different choices in assigning edge incidences to the vertices of the replacement cliques yield isomorphic truncations. Thus, for a fixed $H$, the clique truncation $\Tr(H)$ is unique up to isomorphism.

A \emph{triangle decomposition} of a graph $G$ is a partition
$\{V_1,\ldots,V_k\}$ of $V(G)$ such that $G[V_i]\cong K_3$ for every $i$.
Given such a decomposition, contracting each triangle $G[V_i]$ to a single
vertex, while retaining the multiplicities of edges between distinct triangles,
is called \emph{triangle contraction}.

When $H$ is cubic, every block $B_v$ of $\Tr(H)$ is a triangle. In this case,
we also write $T(H)$ for $\Tr(H)$ and call it the \emph{triangle truncation}
of $H$. In the cubic setting considered here, triangle contraction reverses
triangle truncation; see Palmer, Read and Robinson~\cite{PalmerReadRobinson2002}.
In fact, the exceptional graph in Theorem~\ref{thm:main} is precisely the
triangle truncation $T(K_4)$ of $K_4$.

\section{Power domination and feedback vertex sets in clique truncations}\label{sec:truncation}

For a loopless multigraph $H$ with $\delta(H)\ge 2$ and its clique truncation $\Tr(H)$, we say that a block $B_v$ is \emph{active} when all of its vertices are monitored.

\begin{theorem}\label{thm:truncation-identity}
Let $H$ be a connected loopless multigraph with $\delta(H)\ge 2$. Then
\[
   \gP(\Tr(H))=\fvs(H).
\]
\end{theorem}

\begin{proof}
We first prove that $\gP(\Tr(H))\le \fvs(H)$. Let $X$ be a minimum feedback vertex set of $H$. For each $x\in X$, choose a vertex $s_x\in V(B_x)$ and set
\[
   S:=\{s_x:x\in X\}.
\]
Then $|S|=|X|=\fvs(H)$. Since $B_x$ is a clique and $s_x\in S\cap V(B_x)$, the domination step monitors every vertex of $B_x$. Hence every block $B_x$ with $x\in X$ is active immediately after the domination step.

Let
\[
   F:=\{u\in V(H)\setminus X:B_u\text{ is not yet active}\}.
\]
Since $H[F]$ is an induced subgraph of the forest $H-X$, it is also a forest. If $H[F]$ is nonempty, there exists a vertex $v\in F$ such that
\[
   d_{H[F]}(v)\le 1.
\]
Consequently, at most one edge incidence at $v$ corresponds to an edge whose other endpoint has an inactive block in $\Tr(H)$, and hence at least $d_H(v)-1$ edge incidences at $v$ correspond to active blocks. For each such external edge, all internal neighbors of the corresponding port in the active block are already monitored; hence that port can force the corresponding port of $B_v$ if the latter is not already monitored. Hence at least $d_H(v)-1$ ports of $B_v$ are monitored from outside the block. Since \(B_v \cong K_{d_H(v)}\), we have \(|V(B_v)|=d_H(v)\), and thus at most one vertex of \(B_v\) remains unmonitored. If one vertex $y$ remains unmonitored, choose a monitored port $z\in V(B_v)$ that was monitored through its external edge. The external neighbor of $z$ is already monitored, and every vertex of $B_v$ other than $y$ is monitored, so $y$ is the unique unmonitored neighbor of $z$. Thus $z$ forces $y$, and $B_v$ becomes active. Repeating this leaf-removal argument activates every block. Therefore $S$ is a power dominating set and
\[
   \gP(\Tr(H))\le |S|=\fvs(H).
\]

For the reverse inequality, let \(S\) be any power dominating set of
\(\operatorname{Tr}(H)\), and define
\[
X:=\{v\in V(H):S\cap V(B_v)\neq\varnothing\}.
\]
Since each vertex of \(X\) corresponds to a block containing at least one
vertex of \(S\), we have \(|X|\le |S|\). We show that \(H-X\) is a forest.

Suppose, to the contrary, that \(H-X\) contains a cycle \(C\), where \(C\)
may consist of two parallel edges. Fix a sequential realization of the
forcing process, and let \(B_v\) be the first block corresponding to a
vertex of \(C\) that becomes active. Since \(v\in V(C)\), the two edges of
\(C\) incident with \(v\) correspond to two distinct ports
\(p,q\in V(B_v)\). The corresponding local structures are illustrated in
Figure~\ref{fig:pq}.

\begin{figure}[htbp]
    \centering
    \includegraphics[width=0.65\textwidth]{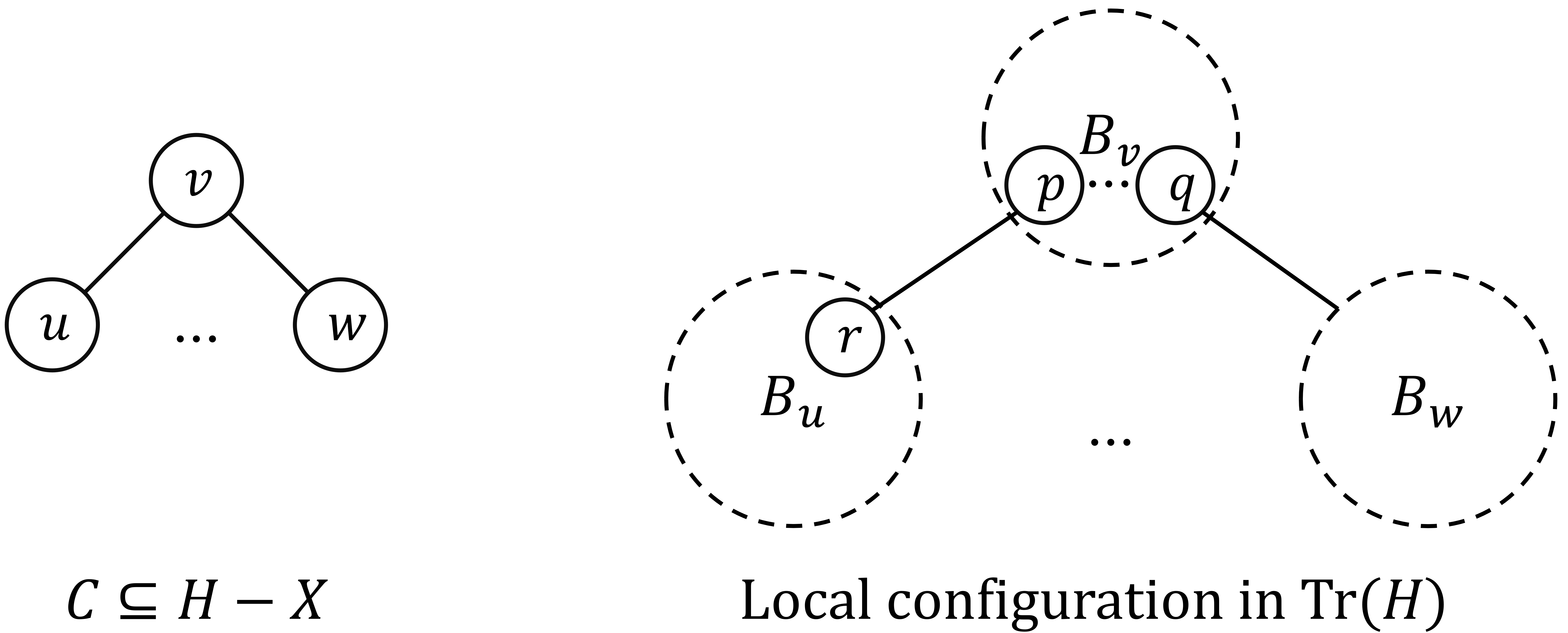}
    \caption{Local structures corresponding to the cycle \(C\).}
    \label{fig:pq}
\end{figure}

We first observe that, before \(B_v\) becomes active, neither \(p\) nor \(q\)
can be monitored from outside \(B_v\) through its corresponding edge of
\(C\). Consider \(p\), and let \(r\in V(B_u)\) be the port adjacent to \(p\)
across the corresponding cycle edge. Since
\(u\in V(C)\subseteq V(H)\setminus X\), the block \(B_u\) contains no vertex
of \(S\). Hence \(p\) cannot be monitored across this edge during the
domination step. If \(p\) were monitored across this edge later, then
\(r\) would have to force \(p\). In that case, \(p\) would be the unique
unmonitored neighbor of \(r\). Therefore all internal neighbors of \(r\)
in the clique \(B_u\) would already be monitored, and since \(r\) itself
is monitored, the whole block \(B_u\) would already be active. This
contradicts the choice of \(B_v\) as the first block on \(C\) to become
active. The same argument applies to \(q\).

Since \(v\notin X\), the block \(B_v\) contains no vertex of \(S\).
Moreover, the two cycle ports \(p\) and \(q\) cannot be monitored from
outside before \(B_v\) becomes active. Thus, before the first internal
force in \(B_v\), at most \(d_H(v)-2\) vertices of \(B_v\) can have been
monitored from outside. Since
\[
B_v\cong K_{d_H(v)}
\quad\text{and hence}\quad
|V(B_v)|=d_H(v),
\]
at least two vertices of \(B_v\) remain unmonitored. Every monitored
vertex of the clique \(B_v\) is adjacent to both of them, so no monitored
vertex has a unique unmonitored neighbor in \(B_v\). Consequently, no
internal force can occur in \(B_v\), and \(B_v\) cannot become active,
a contradiction.

Hence \(H-X\) is a forest. Thus \(X\) is a feedback vertex set of \(H\), and
\[
\phi(H)\le |X|\le |S|.
\]
Minimizing over all power dominating sets \(S\) yields
\[
\phi(H)\le \gamma_P(\operatorname{Tr}(H)).
\]
Together with the previously proved reverse inequality, we obtain
\[
\gamma_P(\operatorname{Tr}(H))=\phi(H).
\]
\end{proof}

\begin{corollary}\label{cor:cubic-identity}
If $H$ is a connected loopless cubic multigraph, then
\[
   \gP(T(H))=\fvs(H).
\]
\end{corollary}

\section{Extremal structure and the main classification}\label{sec:extremal}

\subsection{Feedback vertex sets in subcubic multigraphs}\label{sec:fvs}

\begin{theorem}\label{thm:subcubic-fvs}
Let $H$ be a connected loopless multigraph of order $n$ with $\Delta(H)\le 3$. Then
\[
   \fvs(H)\le \floor{\frac{n}{2}}.
\]
If $n$ is even, then
\[
   \fvs(H)=\frac{n}{2}
   \quad\Longleftrightarrow\quad
   H\cong K_4\ \text{or}\ H\ \text{has a }C_2\text{-factor}.
\]
\end{theorem}

\begin{proof}
Let $A\subseteq V(H)$ be a maximum-cardinality vertex set inducing a forest and put $B=V(H)\setminus A$. By \eqref{eq:fvs-induced-forest}, $\fvs(H)=n-|A|$.
Let $T_1,\dots,T_c$ be the components of $H[A]$ and write $s_i=|V(T_i)|$.

For each $b\in B$, maximality of $A$ implies that $b$ has at least two incident edges into one component $T_i$. Indeed, if $b$ sent at most one edge to each component of $H[A]$, adding $b$ would only join distinct trees at a new vertex and could not create a cycle. For each $i$, define $W_i=\{b\in B:e_H(b,V(T_i))\ge 2\}$. Then
\begin{equation}\label{eq:B-union-W}
   B=\bigcup_{i=1}^c W_i.
\end{equation}

Since $T_i$ is a tree on $s_i$ vertices, it has $s_i-1$ internal edges. The subcubic degree bound gives
\[
   |\nabla_H(V(T_i))|
   =\sum_{x\in V(T_i)}d_H(x)-2|E(T_i)|
   \le 3s_i-2(s_i-1)=s_i+2.
\]
Every vertex in $W_i$ uses at least two edges of $\nabla_H(V(T_i))$, so
\begin{equation}\label{eq:Wi-bound}
   |W_i|\le \floor{\frac{s_i+2}{2}}\le s_i.
\end{equation}
Using \eqref{eq:B-union-W}, we obtain
\[
   |B|
   \le \sum_{i=1}^c |W_i|
   \le \sum_{i=1}^c \floor{\frac{s_i+2}{2}}
   \le \sum_{i=1}^c s_i
   =|A|.
\]
Thus $|A|\ge \ceil{n/2}$ and $\fvs(H)=n-|A|\le \floor{n/2}$.

Assume now that $n$ is even and $\fvs(H)=n/2$. Then $|A|=|B|=n/2$, so every inequality in the preceding chain is an equality. In particular:
\begin{enumerate}[label=(\roman*),leftmargin=2.2em]
  \item the sets $W_1,\dots,W_c$ are pairwise disjoint and partition $B$;
  \item $|W_i|=\floor{(s_i+2)/2}=s_i$ for every $i$, and consequently $s_i\in\{1,2\}$ for every $i$.
\end{enumerate}
We analyze the two possible component orders.

\smallskip
\noindent\emph{Case 1: $s_i=1$.}
Let $T_i$ consist of the single vertex $x$. Since $|W_i|=1$, write $W_i=\{p\}$. By definition of $W_i$, at least two parallel edges join $x$ and $p$. Selecting any two of them gives one component of a $C_2$-factor on $\{x,p\}$.

\smallskip
\noindent\emph{Case 2: $s_i=2$.}
Write $V(T_i)=\{x,y\}$. Since $H[A]$ is a forest, exactly one edge joins $x$ and $y$. Also, $|W_i|=2$; write $W_i=\{p,q\}$. Since $s_i=2$, the preceding edge-boundary estimate gives
\[
   |\nabla_H(V(T_i))|\le s_i+2=4.
\]
On the other hand, since $p,q\in W_i$, each of $p$ and $q$ has at least two incident edges into $\{x,y\}$. Therefore,
\[
   |\nabla_H(V(T_i))|\ge 4.
\]
It follows that $|\nabla_H(V(T_i))|=4$, and each of $p$ and $q$ has exactly two incident edges into $\{x,y\}$. Moreover, each of $x$ and $y$ is incident with the edge $xy$ and has degree at most three, so each has at most two incident edges in $\nabla_H(V(T_i))$. Since these four boundary edges are distributed between $x$ and $y$, each of them has exactly two incident edges into $\{p,q\}$. If
\[
\begin{array}{c|cc}
 &x&y\\ \hline
p&a&b\\
q&c&d
\end{array}
\]
records these edge multiplicities, then every row sum and every column sum equals two. Hence either
\[
   (a,b,c,d)=(2,0,0,2),\qquad (0,2,2,0),
\]
or
\[
   (a,b,c,d)=(1,1,1,1).
\]
These three configurations are illustrated in Figure~\ref{fig:xypq}.

\begin{figure}[H]
    \centering
    \includegraphics[width=0.75\textwidth]{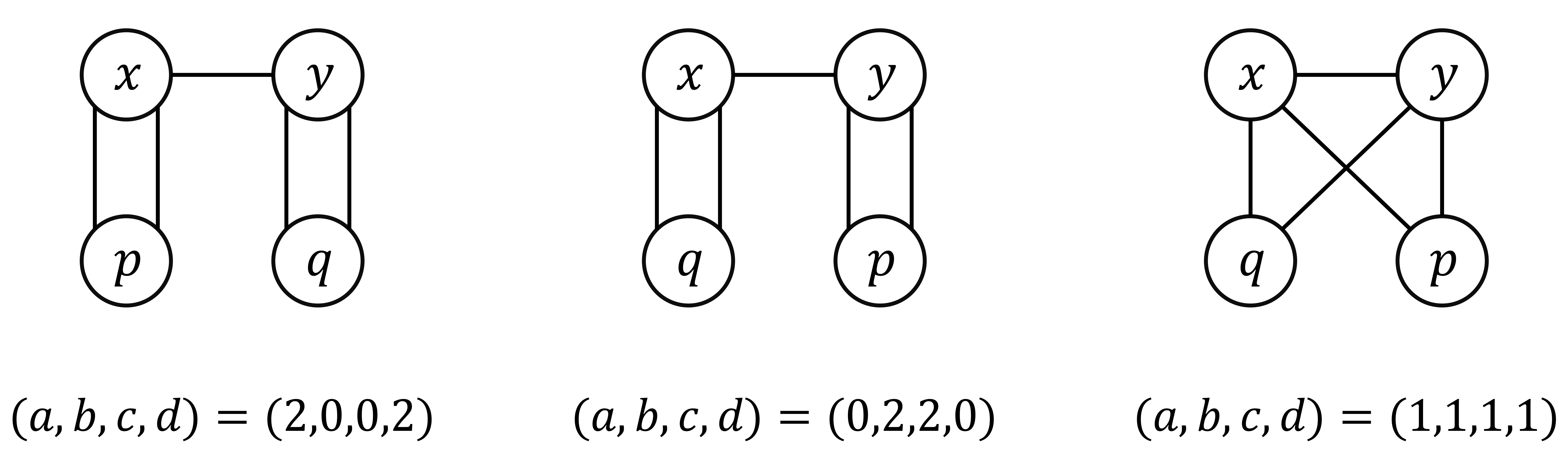}
    \caption{Three possible configurations on $\{x,y,p,q\}$.}
    \label{fig:xypq}
\end{figure}

In either of the first two configurations, the set $\{x,y,p,q\}$ is covered by two vertex-disjoint components of a $C_2$-factor.

It remains to consider the all-one configuration. If $pq\in E(H)$, then the four vertices $x,y,p,q$ induce a $K_4$. Every one of these vertices already has degree three inside this $K_4$ and connectedness implies $H\cong K_4$.

Suppose instead that $pq\notin E(H)$. Every vertex of $B$ has at least two incident edges to $A$, so $\Delta(H[B])\le 1$. Thus $H[B]$ is a forest whose components are isolated vertices and single edges. Since $p$ and $q$ are nonadjacent, they lie in distinct components of $H[B]$. In the induced subgraph $H[B\cup\{x\}]$, the new vertex $x$ is adjacent precisely to $p$ and $q$, so adding $x$ joins two distinct forest components and creates no cycle. Therefore $B\cup\{x\}$ induces a forest of order $n/2+1$, contradicting the maximality of $A$. This subcase is impossible.

If $H\not\cong K_4$, the vertices of every set $T_i\cup W_i$ can therefore be partitioned into pairs, each joined by two selected parallel edges. Because the $T_i$ partition $A$ and the $W_i$ partition $B$, the resulting two-edge components are pairwise vertex-disjoint and span $H$. Hence $H$ has a $C_2$-factor.

Conversely, if $H\cong K_4$, deleting any single vertex leaves a triangle, whereas deleting two vertices leaves a forest. Hence $\fvs(H)=2=|V(H)|/2$. If $H$ has a $C_2$-factor, every feedback vertex set must contain at least one vertex from each component of that factor. Since these components are pairwise vertex-disjoint and together cover all $n$ vertices of $H$, there are $n/2$ such components, and hence $\fvs(H)\ge n/2$. Combined with the upper bound proved above, this yields $\fvs(H)=n/2$.
\end{proof}

\begin{corollary}\label{cor:fvs-gap}
Let $H$ be a connected loopless subcubic multigraph of even order. If $H\not\cong K_4$ and $H$ has no $C_2$-factor, then
\[
   \fvs(H)\le \frac{|V(H)|}{2}-1.
\]
\end{corollary}

\begin{proof}
By Theorem~\ref{thm:subcubic-fvs}, equality at $|V(H)|/2$ is impossible. The claim follows because $\fvs(H)$ is an integer.
\end{proof}

\subsection{Triangle truncations and cycle factors}\label{sec:decomposition}

To represent the graphs under consideration as triangle truncations of cubic multigraphs, we first establish the following structural lemma.

\begin{lemma}\label{lem:triangle-decomposition}
Let $G$ be a connected simple claw-free diamond-free cubic graph with $G\not\cong K_4$. Then every vertex of $G$ lies in exactly one triangle. Consequently, $G$ has a unique triangle decomposition. Contracting each triangle yields a connected loopless cubic multigraph $H$ such that
\[
   G\cong T(H).
\]
\end{lemma}

\begin{proof}
Let $v$ be an arbitrary vertex of $G$. If no two neighbors of $v$ were adjacent, then $\{v\}\cup N_G(v)$ would induce a claw. Thus $v$ lies in a triangle.

Suppose that a vertex \(v\) lies in two distinct triangles. Since \(G\) is cubic, we have \(d_G(v)=3\). Let \(N_G(v)=\{x,y,z\}\). The two triangles containing \(v\) use two distinct pairs of neighbors of \(v\), and therefore the subgraph induced by \(N_G(v)\) contains at least two edges.

If exactly two edges are present in \(G[N_G(v)]\), say \(xy,xz\in E(G)\) and \(yz\notin E(G)\), then the subgraph induced by \(\{v\}\cup N_G(v)\) is isomorphic to a diamond. This contradicts the assumption that \(G\) is diamond-free. If all three edges are present in \(G[N_G(v)]\), then \(G[\{v\}\cup N_G(v)]\cong K_4\). Every vertex of this \(K_4\) already has degree three within the subgraph. Since \(G\) is cubic, no vertex of this \(K_4\) can have a neighbor outside it. Because \(G\) is connected, we obtain \(G\cong K_4\), which is again excluded.

Therefore, no vertex of \(G\) can belong to two distinct triangles. Hence, every vertex belongs to at most one triangle. Together with the existence of a triangle containing every vertex, this implies that the triangles form a unique partition of \(V(G)\).

Each vertex has two neighbors in its triangle and therefore exactly one neighbor outside it. Thus every triangle has exactly three external edges. Contract all triangles, retaining multiplicity among edges between distinct triangles. The resulting multigraph $H$ is connected and cubic. It is loopless because an external edge cannot join two vertices of the same triangle in a simple graph. For each vertex of $H$, its three edge incidences correspond to the three vertices of the triangle that was contracted, because each vertex of that triangle was incident with exactly one external edge. Replacing the vertex of $H$ by a triangle and attaching each incident edge to its corresponding triangle vertex therefore exactly reverses the contraction and reconstructs $G$. This is precisely the triangle-truncation construction, and hence $G\cong T(H)$.
\end{proof}

For $G\not\cong K_4$ as above, Lemma~\ref{lem:triangle-decomposition} gives $|V(G)|=3|V(H)|$. Since $H$ is cubic, the Handshaking Lemma gives
\[
   3|V(H)|=\sum_{v\in V(H)} d_H(v)=2|E(H)|,
\]
so $|V(H)|$ is even. Therefore $|V(G)|=3|V(H)|$ is divisible by six.

We next relate $C_2$-factors of $H$ to $C_6$-factors of $T(H)$.

\begin{lemma}\label{lem:factor-correspondence}
Let $H$ be a loopless cubic multigraph. Then
\[
   T(H)\text{ has a }C_6\text{-factor}
   \quad\Longleftrightarrow\quad
   H\text{ has a }C_2\text{-factor}.
\]
\end{lemma}

\begin{proof}
Let $F$ be a $C_6$-factor of $T(H)$ and consider a triangle block $\Delta$. Let
\[
   i:=|E(F)\cap E(\Delta)|,
\]
that is, $i$ is the number of edges of $F$ that belong to the triangle $\Delta$, and let $e$ be the number of external edges of $F$ incident with $\Delta$. Summing degrees in $F$ over the three vertices of $\Delta$ gives $2i+e=6$.
Since $0\le i,e\le 3$, the only possibilities are $(i,e)=(3,0)$ and $(i,e)=(2,2)$. The first would make $\Delta$ itself a $C_3$ component of $F$, impossible because every component of $F$ is a $C_6$. Hence every triangle block uses exactly two external edges and its two selected internal edges form a length-two path through all three vertices.

We have shown that every triangle block satisfies $(i,e)=(2,2)$. Hence the two selected internal edges in each block form a path through all three vertices, while exactly two selected external edges leave the block. Since each component of $F$ is a $C_6$, it contains exactly six vertices and therefore consists of exactly two triangle blocks, joined by the two selected external edges. Contracting these two triangle blocks to their corresponding vertices in $H$ turns those two external edges into two parallel edges. Thus each $C_6$ component of $F$ contracts to a $C_2$, and all such components together form a $C_2$-factor of $H$.

\begin{figure}[H]
    \centering
    \includegraphics[width=0.4\linewidth]{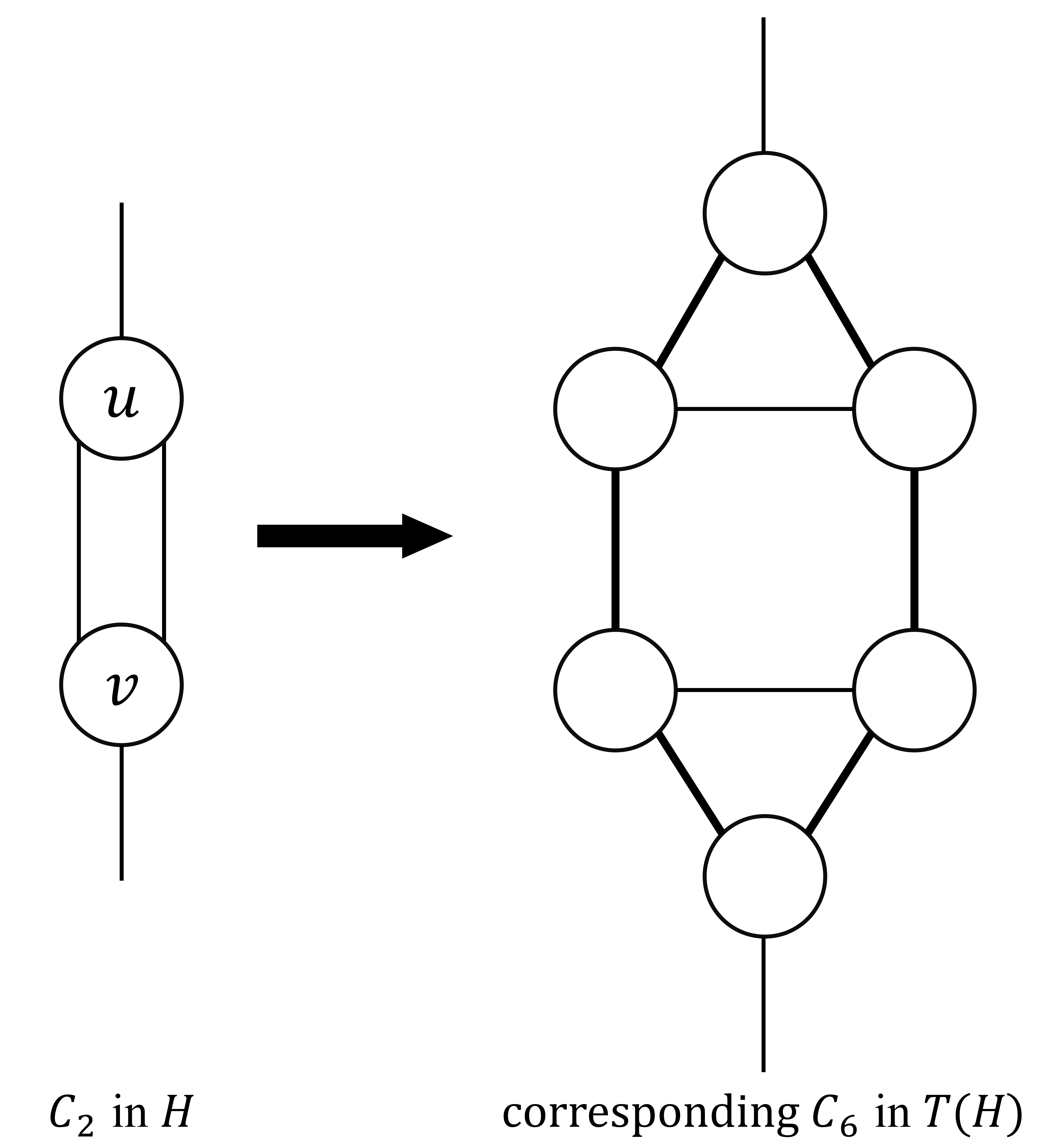}
    \caption{A pair of parallel edges and its corresponding $C_6$.}
    \label{fig:c2-c6}
\end{figure}

Conversely, let $Q$ be a $C_2$-factor of $H$. For each component of $Q$ on vertices $u$ and $v$, the two parallel factor edges use two distinct ports in each of the triangle blocks $B_u$ and $B_v$. In each block, take the two-edge internal path joining those ports through the third vertex. The two internal paths together with the two external edges form a $C_6$. Performing this construction for every component of $Q$ yields pairwise vertex-disjoint $C_6$'s spanning $T(H)$. This local correspondence is illustrated in Figure~\ref{fig:c2-c6}.
\end{proof}

\subsection{Proof of Theorem~\ref{thm:main}}\label{sec:main}

\begin{proof}
The graph $K_4$ itself does not satisfy the equality, since $\gP(K_4)=1$ while $|V(K_4)|/6=2/3$. We may therefore assume $G\not\cong K_4$. By Lemma~\ref{lem:triangle-decomposition}, there is a connected loopless cubic multigraph $H$ such that $G\cong T(H)$ and $n=3|V(H)|$. By Corollary~\ref{cor:cubic-identity},
\[
   \gP(G)=\fvs(H).
\]
Consequently,
\[
   \gP(G)=\frac{n}{6}
   \quad\Longleftrightarrow\quad
   \fvs(H)=\frac{|V(H)|}{2}.
\]
The order of a cubic multigraph is even, so Theorem~\ref{thm:subcubic-fvs} applies and gives
\[
   \fvs(H)=\frac{|V(H)|}{2}
   \quad\Longleftrightarrow\quad
   H\cong K_4\ \text{or}\ H\text{ has a }C_2\text{-factor}.
\]
If $H\cong K_4$, then $G\cong T(K_4)$, as illustrated in Figure~\ref{fig:tk4}. If $H$ has a $C_2$-factor, then $T(H)$, and hence $G$, has a $C_6$-factor by Lemma~\ref{lem:factor-correspondence}. The same implications in reverse prove sufficiency.

Finally, $|V(T(K_4))|=12$. Hence for $n\ge 18$ the exceptional graph cannot occur and equality is equivalent to the existence of a $C_6$-factor.
\end{proof}

\begin{corollary}\label{cor:main-gap}
Let $G$ be a connected simple claw-free diamond-free cubic graph with $G\not\cong K_4$. If $G\not\cong T(K_4)$ and $G$ has no $C_6$-factor, then
\[
   \gP(G)\le \frac{|V(G)|}{6}-1.
\]
\end{corollary}

\begin{proof}
Let $H$ be the multigraph obtained in Lemma~\ref{lem:triangle-decomposition}, so that $G\cong T(H)$. By Lemma~\ref{lem:factor-correspondence}, the assumptions imply that $H\not\cong K_4$ and $H$ has no $C_2$-factor. Apply Corollary~\ref{cor:fvs-gap}, then use $\gP(G)=\fvs(H)$ and $|V(G)|=3|V(H)|$.
\end{proof}

\section{Conclusion}\label{sec:conclusion}

We have completed the equality classification for the Anderson--Kuenzel bound on connected claw-free diamond-free cubic graphs. The main mechanism is the exact identity between power domination on clique truncations and feedback vertex sets in the underlying multigraph. Together with the equality structure of maximum induced forests in subcubic multigraphs and the correspondence between $C_2$- and $C_6$-factors, this proves that the extremal graphs are precisely $T(K_4)$ and the graphs admitting a $C_6$-factor. In particular, for order at least $18$, equality holds if and only if a $C_6$-factor exists.

\section*{Declaration of competing interest}
The authors declare that they have no known competing financial interests or personal relationships that could have appeared to influence the work reported in this paper.

\section*{Data availability}
No data were used for the research described in the article.

\end{document}